\documentclass[11pt,reqno]{amsart}
\usepackage[a4paper,left=27mm,right=27mm,top=23mm,bottom=24mm]{geometry}
\usepackage{amsmath,amssymb,amsthm}
\usepackage{tikz}
\usetikzlibrary{arrows.meta}
\usepackage[hidelinks]{hyperref}
\newtheorem{theorem}{Theorem}[section]
\newtheorem{lemma}[theorem]{Lemma}
\newtheorem{corollary}[theorem]{Corollary}
\newtheorem{proposition}[theorem]{Proposition}
\numberwithin{equation}{section}
\title[The Spherical Cap Conjecture]{A proof and some consequences of the spherical cap conjecture}
\author[Jiashun Jin]{Jiashun Jin\textsuperscript{1}}
\thanks{\textsuperscript{1}\,School of Statistics and Data Science, Southeast University,
Nanjing, China, 211189.\newline Email:
\href{mailto:jiashunmail@gmail.com}{\nolinkurl{jiashunmail@gmail.com}}}
\author[Jiaming Li]{Jiaming Li\textsuperscript{2}}
\thanks{\textsuperscript{2}\,School of Statistics and Data Science, Southeast University,
Nanjing, China, 211189.\newline Email:
\href{mailto:jiamingli19960730@163.com}{\nolinkurl{jiamingli19960730@163.com}}}
\author[Hu Tan]{Hu Tan\textsuperscript{3}}
\thanks{\textsuperscript{3}\,Academy of Mathematics and Systems Science, Chinese Academy of Sciences,
Beijing 100190, China.\newline Email:
\href{mailto:tanhu2020@amss.ac.cn}{\nolinkurl{tanhu2020@amss.ac.cn}}}
\author[Jingming Wang]{Jingming Wang\textsuperscript{4}}
\thanks{\textsuperscript{4}\,Department of Statistics, University of Virginia,
Charlottesville, VA, USA.\newline Email:
\href{mailto:pdw9qv@virginia.edu}{\nolinkurl{pdw9qv@virginia.edu}}}
\date{November 28, 2026}
\hypersetup{pdftitle={A proof and some consequences of the spherical cap conjecture},
pdfauthor={Jiashun Jin, Jiaming Li, Hu Tan, and Jingming Wang},
pdfsubject={Extremal unions of congruent spherical caps}}
\begin{document}
\begin{abstract}
We prove Farber's 1968 conjecture that, for every angular radius, $D+1$
congruent caps on $S^{D-1}$ cover the largest area when their centers form a
regular simplex. We extend the comparison to $3\le N\le D+1$ caps and
determine exactly when the maximizer is unique. In the intermediate range,
the proof compares adjacent facets using the critical
Borell--Brascamp--Lieb inequality and uses equality in this comparison to
identify the regular simplex.
The theorem has consequences in probability, statistics, and information
theory. Conditioning on the Gaussian radius gives a geometric proof that
the regular-simplex correlation matrix yields the stochastically largest
maximum among Gaussian vectors with standard normal marginals. This gives
sharp common cutoffs for one-sided Gaussian multiple testing under arbitrary
correlations, with strong family-wise error rate (FWER) control in finite
samples. The same cutoffs give valid global tests based on marginal screening
scores in Gaussian linear regression. For Gaussian communication channels,
we recover the weak simplex inequality that arose from Shannon's question
about how to arrange equal-energy signals. The decoding result extends to
noise with a radially nonincreasing density.
\end{abstract}
\maketitle

\section{Introduction}\label{sec:intro}
Place $D+1$ points on the unit sphere in $\mathbb R^D$ and draw a cap of
angular radius $\alpha$ about each point. Which configuration covers the
largest fraction of the sphere? In 1968 Farber stated explicitly that the
regular simplex should maximize the covered area for \emph{every} $\alpha$
\cite[Section~1.9, Conjecture~$3'$, pp.~24--25]{farber}. Theorem~\ref{thm:main}
proves this spherical cap conjecture.

For $u\in S^{D-1}$ and $-1\le t\le1$, let
$C(u,t)=\{x\in S^{D-1}:\langle u,x\rangle\ge t\}$, a cap of angular
radius $\arccos t$. Write $\sigma$ for uniform probability on $S^{D-1}$.
For unit centers $U=(u_1,\ldots,u_N)$ set
\[
 h_U(x)=\max_{1\le i\le N}\langle u_i,x\rangle,\qquad
 F_{U,D}(t)=\sigma\{x\in S^{D-1}:h_U(x)\le t\}.
\]
The fraction of the sphere covered by the caps is $1-F_{U,D}(t)$, since
their boundaries have zero surface measure. Let $\Delta_N=(v_1,\ldots,v_N)$
be the vertices of a centered regular simplex of circumradius one in
$\mathbb R^D$.

\begin{theorem}\label{thm:main}
Let $3\le N\le D+1$. For any $N$ centers on $S^{D-1}$ and all
$-1\le t\le1$,
\[
                     F_{U,D}(t)\ge F_{\Delta_N,D}(t).
\]
Define $t_C=1/(N-1)$ and $t_P=\sqrt{(N-2)/(2(N-1))}$. At a fixed $t$ the
regular simplex is the unique maximizing configuration, up to orthogonal
transformations and relabeling, precisely for $t\in[t_C,t_P]$ if $D=N-1$
and for $t\in(0,t_P]$ if $D>N-1$.
\end{theorem}

A Lean~4 formalization of Theorem~\ref{thm:main}, including its sharp
uniqueness range, is available at
\url{https://github.com/lijiaming1996/spherical-cap-lean/tree/v1.0.0}.

\subsection*{Historical background}
The question grew out of two problems from the middle of the twentieth
century. On $S^2$, the optimality of the regular tetrahedron for four caps
follows from the 1948 moment theorem of Fejes T\'oth
\cite[Theorem~2]{ft48} and appears in his 1950 treatment~\cite[p.~27, (4)]{ft}.
In communication theory, Rice recorded in 1950 a question of Shannon about
the optimal arrangement of equal-energy signals in Gaussian noise
\cite[p.~68]{rice}. Landau and Slepian's 1966 geometric bound gives the
regular tetrahedral code for four signals~\cite{ls}. Farber showed in 1968
why the regular simplex no longer attains their bound throughout the
relevant range in higher dimensions~\cite[Sections~1.8--1.9]{farber}.
His fixed-radius conjecture would give optimal decoding for a whole class
of radially decreasing noise densities, including Gaussian noise.
In 1974 Tanner formulated the same angular inequality in terms of the
area cut from each concentric sphere by a simplex with a prescribed
centered inball~\cite[Conjecture~2, p.~615]{tanner}.

The same geometric statement appeared in a different setting in Harangi
and Vir\'ag's 2013 preprint, published in 2015
\cite[Conjecture~2.13]{hv}. They related it to the density of independent sets
in arc-transitive graphs. In 2017 Balitskiy, Karasev and Tsigler
\cite[Conjectures~2.1--2.2 and~3.3--3.4]{bkt} connected it with volumes of
ball unions and measures of circumscribed simplices. In 2026 Mulgund
obtained comparisons for Gaussian decoding and Gaussian maxima
\cite{mulweak,mul}. Conditioning a Gaussian vector on its length averages
over spherical thresholds. The comparison at each prescribed threshold
remained a separate question, stated as Problem~7.1 in~\cite{mul}.

\subsection*{Where the low-dimensional argument stops}
Small caps centered at the vertices of the regular simplex have disjoint
interiors. At the other extreme, sufficiently large caps cover the sphere
when $N=D+1$. Between packing and covering, the tetrahedron has a special
property. To see it, take $N=D+1$ and $D\ge3$. The largest common threshold
for three regular centers is
\[
 t_3=\max_{|x|=1}\min_{1\le i\le3}\langle v_i,x\rangle
     =\frac{|v_1+v_2+v_3|}{3}
     =\sqrt{\frac{D-2}{3D}}.
\]
The average of the three scalar products gives the upper bound, attained
in the direction of their sum. For $D=3$, $t_3=1/3=t_C$: by the time three
cap interiors meet, the four caps cover the sphere. For $D\ge4$ we have
$t_3>1/D=t_C$. Throughout $1/D<t<t_3$, triple overlaps and uncovered
directions coexist even at the proposed optimizer. Pairwise intersection
areas alone therefore no longer give its union area. Farber identified this
interval as the obstruction to the earlier bound
\cite[pp.~25--26]{farber}; see also~\cite[pp.~2--3]{bkt}.

\subsection*{How optimality forces symmetry}
The cap planes $\langle u_i,x\rangle=t$ bound a polyhedron whose intersection
with the sphere is the uncovered region, up to its boundary. The first
variation of uncovered area assigns a nonnegative weight to each ridge
inside the ball. At a minimizer these weights belong to a positive
semidefinite matrix (Section~\ref{sec:variation}). Consider two facets
sharing such a ridge and reflect one into the plane of the other.
In suitable projective coordinates the remaining bounding hyperplanes move
by parallel translation. The critical Borell--Brascamp--Lieb inequality gives
a convexity inequality for the relative masses of the two facets.
The endpoint slopes and positive semidefiniteness force equality
(Section~\ref{sec:reflection}).

The geometric consequence of equality is that a boundary contact on the
unit sphere is a convex combination of two points in the closed unit ball.
Both points must be the contact point itself. A third facet whose ridge
crosses the sphere therefore has its normal fixed by the reflection.
In full dimension, one exterior vertex supplies all the contacts needed
for the $N-1$ reflections interchanging a designated center with each of
the others. These transpositions generate all permutations of the centers,
which forces all pairwise inner products to agree. Section~\ref{sec:symmetry}
also treats configurations of smaller span. The ridge variation and projective
reflection used here appear in the earlier preprint of Jin, Li and Tan~\cite{jlt}.

\subsection*{What follows from a comparison at every radius}
Theorem~\ref{thm:main} orders the random support values $h_U(\Theta)$ for a
uniform direction $\Theta$. Conditioning on the length of a Gaussian vector
gives stochastic domination of Gaussian maxima. Comparing exponential
moments gives the weak simplex inequality for equal-energy Gaussian codes.
Taking an expectation of the support value gives the Euclidean simplex mean
width conjecture, which also has a Gaussian maximum formulation
\cite[Conjectures~1.1 and~1.4]{litvak}. Section~\ref{sec:gaussian} gives the
implications among these comparisons.

For one-sided Gaussian max tests, the regular-simplex maximum supplies a
sharp common cutoff over all correlation matrices. The same cutoff controls
the family-wise error rate for one-sided coordinate tests and applies to
marginal scores in fixed-design Gaussian regression
(Section~\ref{sec:gaussian-tests}). Jin, Ke and Wang give the global
calibration conditional on Gaussian maximum domination~\cite[Theorem~3]{jkw},
for which Mulgund gives a direct proof~\cite[Theorem~1.1]{mul}.

Intersecting congruent Euclidean balls with concentric spheres
gives equal spherical caps. Integrating their areas thus proves the
ball-union conjecture of Balitskiy, Karasev and Tsigler
\cite[Conjecture~2.1]{bkt}. Integrating ball-union volumes over the level
sets of a noise density in turn gives Farber's radial-noise decoding
conjecture~\cite[Section~1.9, Conjecture~2]{farber}, with the weak simplex
conjecture as its Gaussian case (Corollaries~\ref{cor:balls} and~\ref{cor:decoding}).

For a simplex circumscribed about a centered ball, the part of each
concentric sphere inside the simplex is the complement of a cap union.
Integrating these complements proves the radial-measure and Gaussian-measure
conjectures~\cite[Conjectures~3.4 and~3.3]{bkt}. The radial density may even
be nonmonotone (Corollary~\ref{cor:radial}). On $S^d$ each geodesic sphere around the inball
center has an ordinary sphere of directions. Comparing the directions
occupied by each simplex proves the spherical inball-volume conjecture,
posed in~\cite[Open Problem~2]{bezlangi} and~\cite[Problem~1]{basit}, even
after restriction to every concentric ball. Spherical polarity turns its
total-volume form into the spherical mean width inequality
(Corollaries~\ref{cor:spherevol} and~\ref{cor:spherewidth}).

Gaussian maximum domination also gives the Harangi--Vir\'ag independence
bound for arc-transitive graphs (Section~\ref{sec:graphs}).
On infinite arc-transitive graphs there
is a corresponding approximation by independent sets constructed from
independent vertex labels. Proposition~\ref{prop:vertex} shows that on
vertex-transitive graphs of one fixed degree the proposed bound can fail
arbitrarily close to the bottom value $-d$.

The finite Gaussian and arc-transitive graph comparisons also have direct probabilistic proofs. Kabluchko,
Litvak and Zaporozhets~\cite[Proposition~1.1]{klz} identified the
mean-width conjecture with a comparison of expected Gaussian maxima.
Mulgund~\cite{mulweak,mul} obtained the Gaussian decoding and mean-width
bounds, the Gaussian simplex measure comparison, and the graph bound.
Su, Yang, Xu and I~\cite{su} gave independent proofs of the equality cases
for decoding and mean width. The fixed-radius theorem supplies a common geometric proof and
also applies to measures supported on a single sphere.

\section{Packing, covering, and first variation}
\subsection{Packing, covering, and the intermediate range}\label{sec:ranges}
Let $B$ be the open unit ball, and put $c_{ij}=\langle u_i,u_j\rangle$.
For the regular simplex all its off-diagonal entries are $-1/(N-1)$.

\emph{Packing.} For $0<t<1$, two cap interiors are disjoint exactly when
$c_{ij}\le2t^2-1$: the largest simultaneous
threshold is $|u_i+u_j|/2$, attained in the sum direction for a
nonantipodal pair. Thus $\Delta_N$ packs for $t\ge t_P$ and achieves the sum
of the individual cap areas. At $t_P$ any maximizer must pack, and
$0\le|\sum_i u_i|^2=N+2\sum_{i<j}c_{ij}$ forces every
$c_{ij}=-1/(N-1)$. Above $t_P$ a small noncongruent perturbation still packs.

\emph{Covering.} Full coverage at $t>0$ is equivalent, by support functions, to
$t\overline B\subseteq\operatorname{conv}\{u_i\}$. This requires $N=D+1$ and makes the convex hull a simplex.
Let $\beta_i>0$, $\sum_i\beta_i=1$, $\sum_i\beta_i u_i=0$ be the barycentric
coordinates of zero. If $n_i$ is the unit outward normal of the facet
opposite $u_i$ and $h_i$ its support value, then $h_i\ge t$ and
$(1-\beta_i)h_i=-\beta_i\langle u_i,n_i\rangle\le\beta_i$.
Summing gives $(N-1)t\le1$. At $t_C$ equality throughout gives
$h_i=t_C$ and $n_i=-u_i$ for every $i$, hence $c_{ij}=-t_C$.
The regular simplex itself has these supporting planes. It covers for
$t\le t_C$ in full dimension, with room for perturbations when $t<t_C$.
In higher ambient dimension $\Delta_N$ covers for $t\le0$ because its
center sum is zero, as does any tuple containing an antipodal pair.
At $t=\pm1$ the area is constant.

Consequently, it remains to consider
\begin{equation}\label{eq:regime}
 0<t<t_P,\qquad\text{with }t>t_C\ \text{when }N=D+1.
\end{equation}
In this interval every configuration has two cap interiors that overlap
and leaves an open patch uncovered. Indeed, packing would require
$\max_{i<j} c_{ij}\le 2t^2-1<-1/(N-1)$, contrary to
$|\sum_i u_i|^2\ge0$, and the covering criterion excludes full coverage.
For $D=2$, necessarily $N=3$ and $t_C=t_P$, so \eqref{eq:regime}
is empty. Henceforth $D\ge3$.
\subsection{First variation and the ridge weights}\label{sec:variation}
Fix a threshold satisfying \eqref{eq:regime}. A minimizer \(U\) exists by compactness
and continuity of \(F_{U,D}(t)\), which follows by dominated convergence off
the cap boundaries. Its centers are distinct. Removing a duplicate leaves the old union unchanged. Putting this center
in the open uncovered patch strictly increases the covered area.

Also write \(U=[u_1\ \cdots\ u_N]\) and \(G=U^{\mathsf T}U=(c_{ij})\).
For \(x\in\mathbb R^D\), put
\(d_i(x)=t-\langle u_i,x\rangle\),
\(H_i=\{d_i=0\}\), \(P=\bigcap_i\{d_i\ge0\}\) and \(F_i=P\cap H_i\).
Here $F_i$ is the facet in $H_i$, since $t u_i$ belongs to it with all
other inequalities strict. With $\mathcal H^m$ denoting $m$-dimensional
Hausdorff measure, define the symmetric matrix $W$ by
\begin{equation}\label{eq:weights}
 W_{ij}=\frac{\mathcal H^{D-2}(F_i\cap F_j\cap B)}{\sqrt{1-c_{ij}^2}}
  \quad(i\ne j,\ c_{ij}>-1),\qquad W_{ii}=-\sum_{j\ne i}c_{ij}W_{ij}.
\end{equation}
For antipodal centers set \(W_{ij}=0\). A pair is \emph{active} if \(W_{ij}>0\).

\begin{lemma}[First variation]\label{lem:variation}
Let \(h\mapsto U(h)\) be a differentiable path of distinct unit centers, with
\(t\) fixed. The weights \(W_{ij}(h)\) are continuous, and
\begin{equation}\label{eq:variation}
 |S^{D-1}|\,\frac{d}{dh}F_{U(h),D}(t)=\sum_{i<j}W_{ij}(h)c'_{ij}(h).
\end{equation}
At a minimizer, \(UW=0\).
\end{lemma}
\begin{proof}
Here $|S^{D-1}|$ denotes unnormalized surface area. Move \(u_i\) with tangent velocity \(v\). In the latitude coordinates
\(x=q u_i+\sqrt{1-q^2}\,\omega\), \(\omega\in S^{D-2}\subset u_i^\perp\),
surface area has density \((1-q^2)^{(D-3)/2}\,dq\,d\mathcal H^{D-2}(\omega)\).
The moving cap boundary has latitude displacement
\(-h\langle v,x\rangle+o(h)\) at \(q=t\). The changed strip has width \(O(|h|)\);
after \(q=t+h\tau\), dominated convergence applies off the null intersections
with the other walls. Thus the partial derivative, multiplied by \(|S^{D-1}|\), is
\[
 -\int_{F_i\cap S^{D-1}}\frac{\langle v,x\rangle}{\sqrt{1-t^2}}\,d\mathcal H^{D-2}(x)
    =\sum_{j\ne i}W_{ij}\langle v,u_j\rangle .
\]
The equality is the zero flux of the constant field \(v\) on \(F_i\cap\overline B\)
in \(H_i\). The spherical normal is \((x-tu_i)/\sqrt{1-t^2}\) and the wall normal
is \((u_j-c_{ij}u_i)/\sqrt{1-c_{ij}^2}\). For a nonantipodal pair, no third wall contains \(H_i\cap H_j\), since
its normal would lie on the affine line through the two distinct unit centers, and that line meets the sphere only at its endpoints.
The boundary intersections therefore have zero area of dimension \(D-2\).
Near a nonantipodal pair, identify the varying ridge planes by continuous
orthonormal coordinates. Their ball and wall indicators converge almost everywhere
with uniformly bounded support. Near an antipodal pair the ridge plane misses \(B\),
since its squared distance from zero is \(2t^2/(1+c_{ij})\). This proves continuity
and permits summing the partial derivatives. At a minimizer the tangent
projections vanish, so \(\sum_{j\ne i}W_{ij}u_j=-W_{ii}u_i\) for each \(i\).
\end{proof}

\begin{proposition}[Positivity and connectivity]\label{prop:complete}
At a minimizer $W\succeq0$, $W\ne0$, and the graph of active pairs is connected.
\end{proposition}
\begin{proof}
For distinct $i,j$, a sufficient test for activity is
\begin{equation}\label{eq:active}
 c_{ij}>2t^2-1,\qquad c_{ik}+c_{jk}<1+c_{ij}\quad(k\ne i,j).
\end{equation}
Indeed \(t(u_i+u_j)/(1+c_{ij})\) then lies in \(H_i\cap H_j\cap B\) with all
third inequalities strict. A closest pair maximizes \(c_{ij}\), with
\(c_{ij}\ge-1/(N-1)=2t_P^2-1\) by \(|\sum_i u_i|^2\ge0\). Since \(2c_{ij}<1+c_{ij}\), it passes
\eqref{eq:active}. In particular \(W\ne0\) and \(UW=0\) forces
\(r=\operatorname{rank}U\le N-1\).

If \(r<D\), choose a unit vector \(e\perp\operatorname{span}(U)\). For each \(\eta\in\mathbb R^N\), set
\(u_i(h)=(u_i+h\eta_i e)/\sqrt{1+h^2\eta_i^2}\).
Differentiating their inner products in \eqref{eq:variation} and integrating
using continuity gives
\[
 |S^{D-1}|\big(F_{U(h),D}(t)-F_{U,D}(t)\big)
      =\tfrac12h^2\eta^{\mathsf T}W\eta+o(h^2).
\]
Minimality gives \(W\succeq0\). If \(r=D\), then \(D=N-1\) and
\(UW=0\) gives \(\operatorname{rank}W\le1\). Since
\((W\mathbf1)_i=\sum_{j\ne i}(1-c_{ij})W_{ij}\ge0\), with strict inequality
at each end of an active edge, \(\mathbf1^{\mathsf T}W\mathbf1>0\) gives
\(W\succeq0\) in this case as well.

Let \(J\) be a component containing an active edge. The vector \(W\mathbf1_J\)
is positive on \(J\), zero elsewhere, and belongs to \(\ker U\). If \(J\) were
proper, pairing this positive balance with any \(u_j\), \(j\notin J\), shows
that the largest cross-cut scalar product \(c_{ij}\) is nonnegative. It exceeds
\(2t^2-1\) since \(t<t_P<1/\sqrt2\). For each third vertex one of the two
terms in \eqref{eq:active} is a cross-cut entry and the other is less than one.
Thus \(ij\) is active, a contradiction. The graph is connected.

\end{proof}

\section{Reflection and identification of the maximizer}\label{sec:reflection}

For $i\ne j$, let $R_{ij}$ denote the linear reflection in
$(u_i-u_j)^\perp$. It exchanges $u_i$ and $u_j$ and sends $H_j$ to
$H_i$. For any $k$ one has
\begin{equation}\label{eq:fix}
 R_{ij}u_k=u_k\quad\Longleftrightarrow\quad c_{ik}=c_{jk}.
\end{equation}
We compare the facets $F_i$ and $R_{ij}F_j$ in their common plane.
\begin{lemma}[Reflection at a ridge]\label{lem:reflection}
Suppose $UW=0$, $W$ is positive semidefinite, and $ij$ is active. Then
\begin{enumerate}
\item $W_{ij}^2=W_{ii}W_{jj}$.
\item If $k\ne i,j$, $ik$ is active, and $F_i\cap F_k$ contains a point
outside $\overline B$, then $R_{ij}u_k=u_k$.
\end{enumerate}
\end{lemma}

Fix an active pair $ij$ satisfying the hypotheses of Lemma~\ref{lem:reflection}. Put
$a=W_{ii}$, $b=W_{jj}$ and $w=W_{ij}>0$. The principal block is positive
semidefinite, so $a,b>0$ and $w^2\le ab$. We will obtain the reverse
inequality and identify exactly what its equality means on the sphere.

\subsection{A projective chart on the two facets}
Write $c=c_{ij}$, $s=d_j|_{H_i}$ and $n=D-1$.
Reflection $R$ in $(u_i-u_j)^\perp$ sends $u_i$ to $u_j$. For $x\in H_i$,
\[
 Rx=x-\frac{s}{1-c}(u_i-u_j),\qquad d_k(Rx)=d_k(x)+\delta_k s,\qquad
 \delta_k=\frac{c_{ik}-c_{jk}}{1-c}.
\]
Every wall displacement is proportional to the same $s$. Dividing by $s$
turns each displacement into a constant. Put $z=x/s$ where $s>0$. Its image belongs to the affine $n$-plane
$\Pi=\{z:\langle u_i-u_j,z\rangle=1\}$ and has affine height
$\xi(z)=\langle u_i,z\rangle/t=1/s$. The inverse is $x=z/\xi(z)$.
Let $\ell_k(z)=\langle u_i-u_k,z\rangle$, $K=\{z\in\Pi:|z|\le\xi(z)\}$, and define
\[
 C_\theta=K\cap\bigcap_{k\ne i,j}\{\ell_k+\theta\delta_k\ge0\},\qquad 0\le\theta\le1.
\]
The endpoints are the images of $F_i\cap\overline B$ and $(RF_j)\cap\overline B$
on $s>0$. The defining inequalities are jointly convex in $(z,\theta)$.
The physical measure $d\mathcal H^n(x)/s$ cancels the factor $s$ in the
wall velocity. Equating the solid-angle elements on $H_i$ and $\Pi$, whose distances from zero
are $t$ and $1/|u_i-u_j|$, gives
\[
 d\mu(z)=\frac{\xi(z)^{-n}}{t|u_i-u_j|}\,d\mathcal H^n(z)
        =\frac{d\mathcal H^n(x)}{s}.
\]
\subsection{Relative mass and endpoint variations}
For sets $A\subset K$ with $\mu(A\triangle C_0)<\infty$, let
$m(A)=\int(\mathbf1_A-\mathbf1_{C_0})\,d\mu$, $E(A)=e^{-m(A)/w}$ and
$I_A(H)=\mu(A\cap\{\xi\le H\})$. All $C_\theta$ satisfy this finiteness condition.
Each moving wall has nonzero tangential gradient on $\Pi$, since three distinct
unit centers cannot lie on an affine line. In a dyadic annulus of radius $L$,
a wall displaced by $h$ sweeps volume $O(|h|L^{n-1})$, with density $O(L^{-n})$
on $K$. Summing gives a tail of order $O(|h|/L)$ beyond radius $L$.
On bounded subsets of $K$ the density is bounded since $\xi\ge|z|\ge1/|u_i-u_j|$.

For each fixed $v>0$,
\begin{equation}\label{eq:shift}
 I_A(vH)-I_{C_0}(H)\ \longrightarrow\ m(A)+w\log v .
\end{equation}
Indeed $I_{C_0}(H)=\int_{1/H}^\infty L(h)\,dh/h$, where
$L(h)=\mathcal H^{D-2}(F_i\cap\overline B\cap\{s=h\})/\sqrt{1-c^2}$ by coarea.
Here $L(h)\to w$ as $h\downarrow0$: translate to the common ridge plane and use
dominated convergence off its null intersections with the sphere and third walls.
Integration over the short logarithmic interval and the integrable indicator
difference give \eqref{eq:shift}. Thus $E(A)$ is the unique height factor
that matches the truncated mass of $A$ to that of $C_0$ up to $o(1)$.

Write $m_\theta=m(C_\theta)$. The equilibrium equation $UW=0$ gives the endpoint fluxes
\begin{equation}\label{eq:flux}
 m'_0=W_{ij}-W_{ii},\qquad m'_1=W_{jj}-W_{ij}
\end{equation}
with one-sided derivatives. At zero the $k$th half-space advances normally at
signed speed $\delta_k/|\nabla_\Pi\ell_k|$. On compact sets differentiate by
slicing normally to each wall and telescoping differences of half-space indicators.
At the endpoint, the other walls and the cone boundary meet this wall in a
set of zero wall measure: in the original facet plane these are sections of
other distinct hyperplanes and of the sphere. The tail of the
difference quotient is $O(1/L)$ by the slab bound. Pull back the wall integral
by coarea: the level function is $d_k/s$, with gradient $\nabla_{H_i}d_k/s$
on its zero set. The weight $1/s$ cancels and the flux is $\delta_k W_{ik}$;
an antipodal wall is absent. The set $s=0$ has null ridge area on $F_i\cap F_k$: containment of its ridge plane in $H_j$ would force three centers to be collinear. Summing gives $m'_0=\sum_{k\ne i,j}\delta_k W_{ik}=w-W_{ii}$ by column $i$
of $(G_{i\cdot}-G_{j\cdot})W=0$, which follows from $GW=U^{\mathsf T}UW=0$.
For the chart with $i,j$ interchanged the new coordinate is $z'=Rz$.
It has $\xi'(Rz)=\xi(z)$, $\ell'_k(Rz)=\ell_k(z)+\delta_k$ and
$\delta'_k=-\delta_k$. Thus the new relative mass at $\theta$ is
$m_{1-\theta}-m_1$. Applying the first endpoint formula in the new chart
gives $m'_1=W_{jj}-w$.

\subsection{Convexity and equality in the interpolation}
For $A=C_\alpha$, $A'=C_\beta$, $0<\lambda<1$, write
$M=(1-\lambda)A+\lambda A'$ and $\gamma=(1-\lambda)\alpha+\lambda\beta$.
We claim
\begin{equation}\label{eq:rel-chord}
 E(C_\gamma)\le E(M)\le (1-\lambda)E(A)+\lambda E(A').
\end{equation}
Indeed $A\cap A'\subset M\subset C_\gamma$, so $M\triangle C_0$ has finite
mass. The set $M$ is closed: boundedness of $(1-\lambda)y+\lambda y'$ bounds
the two positive heights $\xi(y),\xi(y')$, hence the two norms on $K$.
Truncate $A,A'$ at heights $E(A)H,E(A')H$. By \eqref{eq:shift}
their masses are both $I_{C_0}(H)+o(1)$. For compact sets $X,Y\subset K$ of positive mass, the critical
Borell--Brascamp--Lieb inequality~\cite{bo,bl} gives
\begin{equation}\label{eq:bbl}
 \mu((1-\lambda)X+\lambda Y)\ge\min\{\mu(X),\mu(Y)\}.
\end{equation}
Indeed, on the positive-height half-space the $(-1/n)$th power of the
density is a constant times the affine function $\xi$.
Applying the functional inequality in dimension $n$ to the density
restricted to $X$, $Y$ and $(1-\lambda)X+\lambda Y$ gives the displayed
minimum at the endpoint exponent $-1/n$; see~\cite[Theorem~10.1]{gardner}.
For $H$ large the two truncations above have positive mass. Their
Minkowski combination lies in $M$ below height $vH$, where
$v=(1-\lambda)E(A)+\lambda E(A')$. Using \eqref{eq:shift} on $M$
gives $m(M)+w\log v\ge0$, the upper bound in \eqref{eq:rel-chord}.
The lower bound follows from inclusion.

In particular $q(\theta)=E(C_\theta)$ is convex. Put $r=q(1)>0$ and note
$q(0)=1$. Its chord slope lies between the two endpoint derivatives, so
\eqref{eq:flux} gives
\[
 \frac{a}{w}-1=q'(0+)\le r-1\le q'(1-)=r(1-b/w).
\]
This says $a/w\le r\le w/b$, whereas $w^2\le ab$. Hence $ab=w^2$ and
the left supporting line coincides with the chord. The function $q$ is
affine. Taking $A=C_0$, $A'=C_1$, $\lambda=\theta$ in \eqref{eq:rel-chord}
gives $\mu(C_\theta\setminus M)=0$. Here $C_\theta$ is convex with nonempty
interior: perturb a strict point of the common ridge inside $B$ slightly into
$s>0$ within $H_i$. A closed subset of such a set with full measure for an
everywhere positive density is the whole set. Thus
\begin{equation}\label{eq:exact-chord}
 C_\theta=(1-\theta)C_0+\theta C_1\qquad(0<\theta<1).
\end{equation}

\subsection{Spherical contact and the third normal}
At $z\in C_\theta$ with $|z|=\xi(z)$, write $z=(1-\theta)y+\theta y'$ as in
\eqref{eq:exact-chord}. In physical coordinates the three points
$x=z/\xi(z)$, $x_0=y/\xi(y)$ and $x_1=y'/\xi(y')$ satisfy
\[
 x=\frac{(1-\theta)\xi(y)}{\xi(z)}\,x_0+
   \frac{\theta\xi(y')}{\xi(z)}\,x_1 .
\]
The coefficients are positive and sum to one. Since $|x|=1$ and both
$x_0,x_1$ lie in the closed ball, strict convexity gives $x_0=x_1=x$.
The chart is injective, hence $y=y'=z$. Every spherical contact of an
interpolated facet belongs to both endpoint facets.

\begin{figure}[htbp]
\centering
\begin{minipage}{.34\textwidth}\centering
\begin{tikzpicture}[scale=1.15, line cap=round, line join=round,
                     every node/.style={font=\scriptsize}]
\draw[black!70] (0,0) circle[radius=1.32];
\draw[black!60] (-1.37,-.64) -- (1.30,-.64) node[right] {$s=0$};
\draw[thick] (-.25,-.64) -- (.17,1.46);
\draw[thick,dashed] (-.25,-.64) -- (.84,1.38);
\fill (-.25,-.64) circle[radius=1.35pt];
\fill (.1405,1.3125) circle[radius=1.6pt];
\fill (.69994,1.11915) circle[radius=1.6pt];
\node[above left,inner sep=2pt] at (.1405,1.3125) {$x_0$};
\node[right,inner sep=3pt] at (.69994,1.11915) {$x_\theta$};
\end{tikzpicture}
\end{minipage}\hfill\begin{minipage}{.62\textwidth}
\caption{A two-dimensional facet plane. The circle is its intersection with the
unit sphere. The solid and dashed walls, $d_k=0$ and $d_k+\theta\delta_k s=0$,
meet on $s=0$. A nonzero tilt changes the contact point from $x_0$ to
$x_\theta$. Exact interpolation forces $\delta_k=0$ when the active ridge
crosses the sphere.}
\label{fig:contact}
\end{minipage}
\end{figure}
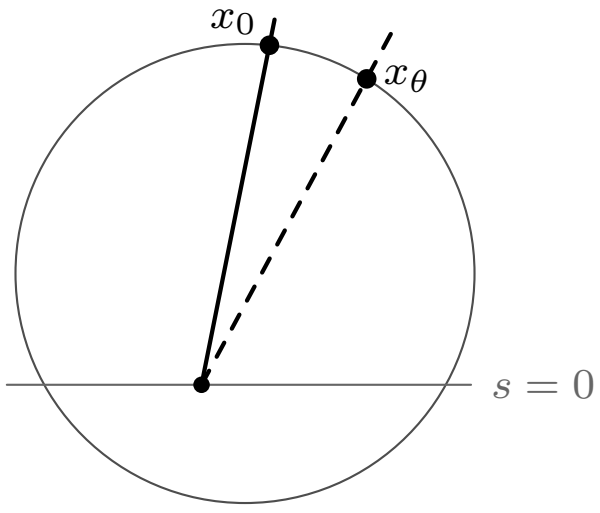

For the second assertion of Lemma~\ref{lem:reflection}, suppose the active ridge $F_i\cap F_k$ has a point
outside $\overline B$. Choose $y_-,y_+$ on that ridge with
$|y_-|<1<|y_+|$ and all their other defining inequalities strict. The interior point exists by
activity and the null third walls, and the exterior point can be moved toward it.
In $H_i$ project both points onto the moving plane
$d_k+\theta\delta_k s=0$. Its tangential normal at $\theta=0$ is nonzero.
For all sufficiently small $\theta>0$ the two projections stay on opposite
sides of the sphere, with $s>0$ and all other interpolated inequalities strict.
Their segment meets the sphere at a point $x$ of the moving wall.
Then $z=x/s\in C_\theta$ is a spherical contact, hence $z\in C_0\cap C_1$.
The two numbers $\ell_k(z)$ and $\ell_k(z)+\delta_k$ are nonnegative
and their strict convex combination is zero. Both vanish, yielding
$\delta_k=0$, or $c_{ik}=c_{jk}$. By \eqref{eq:fix}, the reflection fixes $u_k$, completing the proof of
Lemma~\ref{lem:reflection}. Figure~\ref{fig:contact} illustrates the contact
in a two-dimensional section.

\subsection{Identification of the maximizer}\label{sec:symmetry}
\begin{proof}[Proof of Theorem~\ref{thm:main}]
By Section~\ref{sec:ranges} it suffices to consider \eqref{eq:regime}.
Fix a minimizer and use the matrix $W$ of Section~\ref{sec:variation}.
Write $r=\operatorname{rank} U$. We exhibit a tree such that reflection in
each edge bisector exchanges its two endpoints and fixes all the other centers.

\emph{Full span, $r=D$.} Here $D=N-1$ and $W$ already has rank one.
Write $W=vv^{\mathsf T}$. On any active edge the two entries of $v$ have
the same nonzero sign. Connectivity gives $v>0$ after a global sign
choice. In particular every pair is active and $Uv=0$.
Normalize $v$ to $\beta$ with $\sum_i\beta_i=1$. Then $P$ is a simplex:
the coordinates $y_i=\beta_i d_i(x)/t$ sum to one, and their affine map has
rank $D$, so it maps $P$ bijectively onto $\{y\ge0:\sum y_i=1\}$.
A strictly uncovered unit direction extends radially to a point of $P$
outside $\overline B$. By convexity some vertex $x_\ell$ of $P$ is outside
as well. This vertex lies on every facet except $F_\ell$.

Take the star centered at $\ell$. For the edge $\ell i$ and any
$k\notin\{\ell,i\}$, the ridge $F_i\cap F_k$ is active and contains
$x_\ell$. Lemma~\ref{lem:reflection}(2), applied to the pair $i,\ell$,
gives $R_{i\ell}u_k=u_k$. This verifies every transposition of the star using the same vertex $x_\ell$.

\emph{Deficient span, $r<D$.} Choose any spanning tree of the active graph.
By Lemma~\ref{lem:reflection}(1), each tree edge attains equality in
Cauchy--Schwarz in a Gram representation of $W$. Its positive inner product
makes the two Gram vectors positive multiples of one another. Following the
tree gives $W=vv^{\mathsf T}$ with $v>0$; hence every pair is active.
Each ridge now reaches outside the ball: translate an interior point of the
ridge along a common normal to the centers. For any edge $ij$ of the
\emph{same tree} and any third center $k$, part (2) gives $R_{ij}u_k=u_k$.

In both cases the resulting transpositions generate all permutations of the
centers. Their orthogonal realizations preserve scalar products, so
$c_{ij}=c$ for all $i\ne j$. Thus $G=(1-c)I+c\mathbf1\mathbf1^{\mathsf T}$. The centers are distinct,
so $c<1$, and the nonzero relation $Uv=0$ makes $G$ singular. Its
eigenvalue on $\mathbf1^\perp$ is $1-c>0$, forcing $1+(N-1)c=0$. The resulting Gram matrix determines $\Delta_N$ up to
an orthogonal transformation.
\end{proof}
\section{Consequences and statistical applications}\label{sec:consequences}
\subsection{Gaussian maxima, decoding, and Euclidean mean width}\label{sec:gaussian}
\begin{corollary}[Gaussian maxima]\label{cor:gaussian}
For $N\ge3$ and any centered jointly Gaussian vector $(Y_1,\ldots,Y_N)$ with unit
variances, and independent standard normals $Z_1,\ldots,Z_N$ with
$\bar Z=N^{-1}\sum_iZ_i$,
\[
 \max_iY_i\ \le_{\rm st}\ 
 \sqrt{\frac{N}{N-1}}\bigl(\max_i Z_i-\bar Z\bigr).
\]
Here $\le_{\rm st}$ denotes first-order stochastic domination.
At each positive threshold the distribution functions are unequal
unless all off-diagonal covariances are $-1/(N-1)$. In particular,
\[
  \mathbb E\max_iY_i\ \le\sqrt{N/(N-1)}\,\mathbb E\max_i Z_i
\]
with equality exactly for that covariance matrix. This is the Gaussian
maximum formulation in~\cite[Conjecture~1.4]{litvak}.
\end{corollary}
\begin{proof}
Represent the covariance matrix as the Gram matrix of unit vectors $u_i$
in $\mathbb R^N$, allowing singular matrices. For a standard Gaussian
vector $G$ in this space, $(\langle u_i,G\rangle)_i$ has the law of $Y$.
Conditional on $|G|=r$, the maximum has distribution function
$F_{U,N}(t/r)$, extended by $0$ below $-1$ and by $1$ above $1$.
Apply Theorem~\ref{thm:main} and integrate. For regular centers the
covariance is that of $\sqrt{N/(N-1)}(Z_i-\bar Z)_i$. At $t>0$ the
Gaussian radius gives positive mass to every neighborhood of $t/t_P$,
where a nonregular configuration yields a strict comparison. Integrating
the distribution-function difference gives the expectation assertion,
using $\mathbb E\bar Z=0$.
\end{proof}
For $N=2$ the simplex maximum is distributed as $|Z_1|$. At $t\ge0$ the
union bound gives $\Pr(\max_iY_i>t)\le 2\Pr(Z_1>t)=\Pr(|Z_1|>t)$,
with strict inequality for $t>0$ unless $Y_1$ and $Y_2$ have correlation
$-1$, since otherwise $\Pr(Y_1>t,Y_2>t)>0$. For $t<0$ the simplex
upper tail is one.
This recovers the Gaussian maximum domination theorem of
Mulgund~\cite[Theorem~1.1]{mul}.

The same conditioning works for $G=R\Theta$ with any nonnegative radius
$R$ independent of the uniform direction $\Theta$, with a common contribution
at $R=0$.

For uniform $\Theta\in S^{D-1}$, the nearest-center angle
$\min_i\arccos\langle u_i,\Theta\rangle$ is smallest in stochastic order
at the regular simplex by Theorem~\ref{thm:main}, so the simplex minimizes
every nondecreasing angular loss in expectation, with uniqueness up to
congruence for strictly increasing losses. Indeed, the strict tail
inequality at the packing threshold makes the ordered quantiles differ on
a set of positive measure.

\begin{corollary}[Mean width]\label{cor:width}
Let $N\ge3$ and $D\ge N-1$. Among polytopes in the closed Euclidean
unit ball with at most $N$ vertices, the inscribed centered regular
$(N-1)$-simplex uniquely maximizes mean width up to orthogonal maps.
\end{corollary}
\begin{proof}
Write $h_K(\theta)=\max_{x\in K}\langle x,\theta\rangle$, so that
$w(K)=2\,\mathbb E h_K(\Theta)$. For $N$ spherical vertices,
Theorem~\ref{thm:main} compares the upper tails of $h_K(\Theta)$ at every
level. For a nonregular tuple the comparison is strict at the packing
threshold and hence on an interval by continuity. Integration gives the
strict width inequality. Fewer than $N$ vertices can be padded by repetitions.
If a nonsingleton polytope has a vertex $p$ inside the open ball, extend the
ray from another vertex through $p$ to the sphere and replace $p$ by its endpoint.
The new hull strictly contains the old one by extremality of $p$, so its
support function increases on an open set of directions. Repeating gives
the reduction to spherical vertices. Singletons have zero width.
\end{proof}
For example, if $G$ is standard Gaussian in $\mathbb R^D$ and $Z_i$ are
independent standard normals, radial independence and
Corollary~\ref{cor:gaussian} give the value at the regular simplex:
\[
 w(\operatorname{conv}\Delta_N)=
 \frac{2}{\mathbb E|G|}\sqrt{\frac{N}{N-1}}\,\mathbb E\max_{i\le N} Z_i .
\]
Here $\mathbb E\bar Z=0$. This is the Gaussian expression of~\cite{klz}.

For a correlation matrix $\Sigma$, write $M_\Sigma$ for the maximum of
a centered Gaussian vector with covariance $\Sigma$, and let $\Sigma_*$ denote
the regular-simplex correlation matrix of the same size, with off-diagonal
entries $-1/(N-1)$ in size $N$.
Consider $N$ equiprobable signals $au_i$, $a>0$, in standard Gaussian
noise in $\mathbb R^D$, with $3\le N\le D+1$ and $|u_i|=1$. Then $M_\Sigma$
has the law of $h_U(G)$ for $\Sigma=(\langle u_i,u_j\rangle)$ and $G$
standard Gaussian in $\mathbb R^D$. Expanding $|y-au_i|^2$ in the
maximum-likelihood integral gives the correct decoding probability
\begin{equation}\label{eq:gaussian-decoding}
 P_c(aU)=\frac{e^{-a^2/2}}{N}\,\mathbb E e^{aM_\Sigma}.
\end{equation}
Since $x\mapsto e^{ax}$ is increasing, Corollary~\ref{cor:gaussian} shows
that the regular simplex maximizes $P_c(aU)$ at every amplitude $a>0$.
This gives the weak simplex inequality~\cite{mulweak}. The comparison
for noise with a radially nonincreasing density, including the equality
conditions, is given in Corollary~\ref{cor:decoding}.

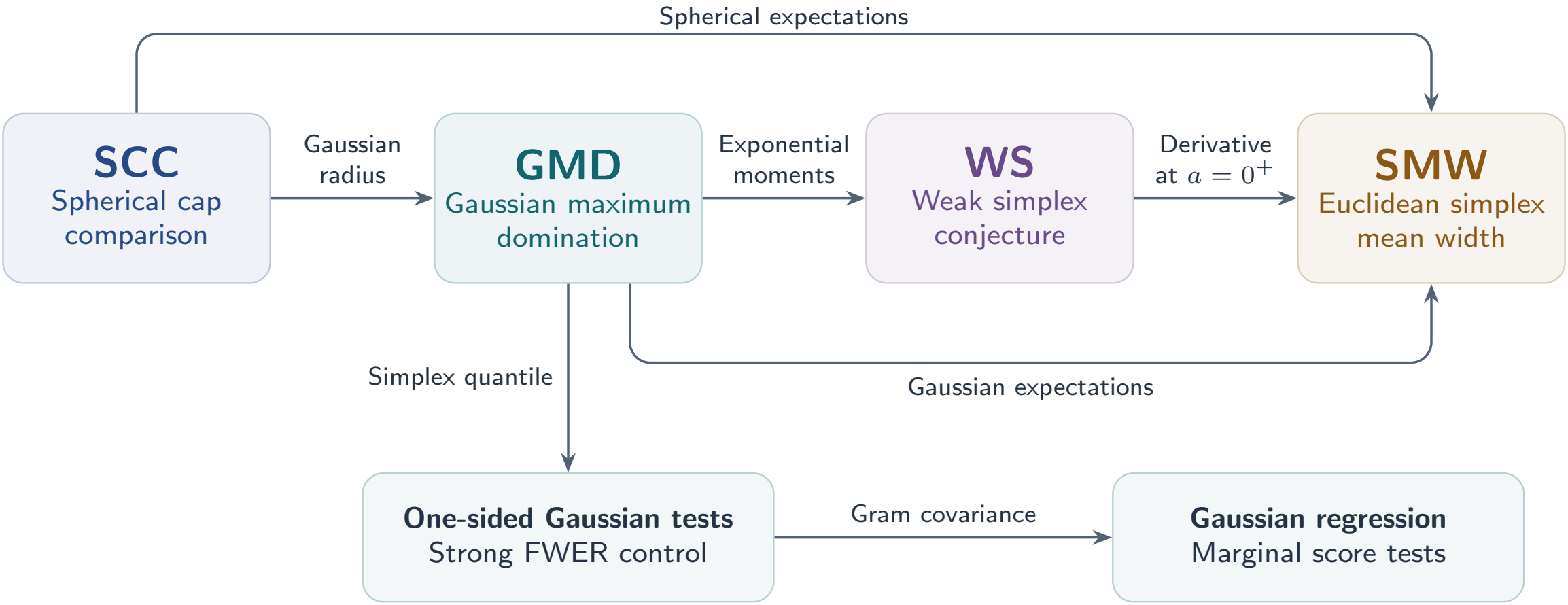
\begin{figure}[!htbp]
\centering
\definecolor{scc}{HTML}{254A86}
\definecolor{gmd}{HTML}{11656D}
\definecolor{ws}{HTML}{694A88}
\definecolor{smw}{HTML}{8B5816}
\definecolor{ink}{HTML}{253244}
\definecolor{arrow}{HTML}{526176}
\begin{tikzpicture}[
  x=1mm,y=1mm,
  result/.style={
    rounded corners=2mm, line width=.45pt, minimum width=26mm,
    minimum height=16.5mm, inner xsep=.9mm,
    align=center, font=\sffamily\fontsize{8}{9.5}\selectfont
  },
  application/.style={
    result, minimum width=40mm, minimum height=12.5mm,
    draw=gmd!30, fill=gmd!5, text=ink
  },
  implication/.style={
    -{Stealth[length=1.9mm,width=1.45mm]},
    draw=arrow, line width=.65pt, rounded corners=2mm
  },
  reason/.style={
    align=center, inner sep=1pt, text=ink, font=\sffamily\fontsize{7}{8.5}\selectfont
  }
]
  \node[result,draw=scc!30,fill=scc!7,text=scc] (scc) at (13,0)
    {\textbf{\large SCC}\\[-.1ex]Spherical cap\\comparison};
  \node[result,draw=gmd!30,fill=gmd!7,text=gmd] (gmd) at (55,0)
    {\textbf{\large GMD}\\[-.1ex]Gaussian maximum\\domination};
  \node[result,draw=ws!30,fill=ws!7,text=ws] (ws) at (97,0)
    {\textbf{\large WS}\\[-.1ex]Weak simplex\\conjecture};
  \node[result,draw=smw!30,fill=smw!7,text=smw] (smw) at (139,0)
    {\textbf{\large SMW}\\[-.1ex]Euclidean simplex\\mean width};

  \draw[implication] (scc.east) -- node[reason,above=1mm]
    {Gaussian\\radius} (gmd.west);
  \draw[implication] (gmd.east) -- node[reason,above=1mm]
    {Exponential\\moments} (ws.west);
  \draw[implication] (ws.east) -- node[reason,above=1mm]
    {Derivative\\at \(a=0^{+}\)} (smw.west);

  \draw[implication] (scc.north) -- (13,16) -- (139,16) -- (smw.north);
  \node[reason,above] at (76,16) {Spherical expectations};
  \draw[implication] ([xshift=6mm]gmd.south) -- (61,-16)
    -- (139,-16) -- (smw.south);
  \node[reason,below=1mm] at (100,-16) {Gaussian expectations};

  \node[application] (tests) at (55,-33)
    {\textbf{One-sided Gaussian tests}\\Strong FWER control};
  \node[application] (regression) at (128,-33)
    {\textbf{Gaussian regression}\\Marginal score tests};
  \draw[implication] (gmd.south) -- node[reason,left=1mm]
    {Simplex quantile} (tests.north);
  \draw[implication] (tests.east) -- node[reason,above=1mm]
    {Gram covariance} (regression.west);
\end{tikzpicture}
\caption{Implications of the spherical cap comparison for Gaussian maxima,
decoding, Euclidean mean width, and one-sided Gaussian testing.}
\label{fig:implications}
\end{figure}

The weak simplex inequality for all $a>0$ compares the
exponential moments in~\eqref{eq:gaussian-decoding}, which agree at
$a=0$. Their right derivatives at zero therefore give
$\mathbb E M_\Sigma\le\mathbb E M_{\Sigma_*}$. These derivatives exist
because Gaussian maxima have finite exponential moments of every order.
Radial independence gives
$w(\operatorname{conv}U)=2\mathbb E M_\Sigma/\mathbb E|G|$,
so this expectation inequality yields the Euclidean simplex mean width
inequality. The same expectation comparison follows directly from
Corollary~\ref{cor:gaussian}. Figure~\ref{fig:implications} summarizes
these implications and the statistical applications below.

\subsection{One-sided Gaussian tests and regression scores}\label{sec:gaussian-tests}
Suppose $X_i=\mu_i+Z_i$ for $1\le i\le N$, where $N\ge2$ and $Z$ is a
centered Gaussian vector with unit variances and an arbitrary correlation
matrix $\Sigma$. For $0<\alpha<1$, let $t_\alpha$ be the unique value
satisfying $\Pr(M_{\Sigma_*}>t_\alpha)=\alpha$. The maximum under
$\Sigma_*$ has a continuous distribution, and its distribution function is
strictly increasing for positive thresholds. Indeed, the simplex Gaussian
law has a positive density on $\mathbf1^\perp$, and the maximum takes values
in every open subinterval of $(0,\infty)$ on an open subset of that
hyperplane. In particular, $t_\alpha>0$.

\emph{One-sided tests.}
The global test rejects when $\max_i X_i>t_\alpha$. Under $\mu=0$, the
Gaussian comparison in Section~\ref{sec:gaussian} bounds the rejection
probability by $\alpha$. Equality at $\Sigma=\Sigma_*$
makes $t_\alpha$ the smallest common cutoff valid over all correlation
matrices. Jin, Ke and Wang state this guarantee conditional on Gaussian
maximum domination~\cite[Theorem~3]{jkw}.
The same cutoff gives strong family-wise error control when testing
$H_i:\mu_i\le0$ against $\mu_i>0$. Reject $H_i$ if $X_i>t_\alpha$.
On each true null coordinate $X_i\le Z_i$, so any false rejection implies
$\max_i Z_i>t_\alpha$. Its probability is at most $\alpha$ for every mean
vector. Equivalently, the common cutoff for the one-sided $p$-values
$1-\Phi(X_i)$ is $1-\Phi(t_\alpha)$, where $\Phi$ is the standard normal
distribution function. The global test uses their minimum.

\emph{Regression marginal scores.}
Let $Y=X\beta+\varepsilon$, where $X$ is a fixed $n\times p$ matrix with
$p\ge2$ and unit-norm columns, and $\varepsilon\sim N(0,I_n)$.
Under $\beta=0$, the marginal score vector $X^{\mathsf T}Y$ is Gaussian
with covariance $X^{\mathsf T}X$ and unit variances. Using the cutoff
for $N=p$ gives a level-$\alpha$ test based on the largest marginal
score. If $p\le n+1$, a regular-simplex design realizes $\Sigma_*$ and
the rejection probability is exactly $\alpha$. If $p>n+1$, the Gram
matrix has rank at most $n<p-1=\operatorname{rank}(\Sigma_*)$.
The strict Gaussian comparison at $t_\alpha$ then gives a rejection
probability less than $\alpha$ for every such design. For $n\ge3$,
the sharp bound under this rank restriction is the problem posed by
Mulgund~\cite[Problem~7.2]{mul}. More generally, one-sided coordinate tests
based on these scores concern the marginal means $(X^{\mathsf T}X\beta)_j$.

\subsection{Unions of Euclidean balls and radial-noise decoding}\label{sec:balls}
For $p=(p_1,\ldots,p_N)$ in the closed ball of radius $a>0$ in
$\mathbb R^D$, let $V_p(b)$ be the volume of the union of the open balls
$B(p_i,b)$. Write $p^*=a\Delta_N$ and $b_P=a\sqrt{N/(2(N-1))}$,
half the edge length of $p^*$. Call a tuple regular if it agrees with
$p^*$ up to an orthogonal map and relabeling.

\begin{corollary}[Euclidean ball unions]\label{cor:balls}
For $2\le N\le D+1$ and $b>0$, $V_p(b)\le V_{p^*}(b)$.
For $b<b_P$ equality holds precisely when all pairwise distances are at
least $2b$. For $b\ge b_P$ it holds precisely for regular tuples.
\end{corollary}
\begin{proof}
Below $b_P$ the simplex balls pack, giving the stated equality criterion.
For two balls, sections parallel to the line of centers show their union
volume increases strictly with separation until the balls touch. We may
therefore take $N\ge3$, $b\ge b_P$.

First suppose $p_i=au_i$, $|u_i|=1$. At radius $r>0$ the covered fraction is
$1-F_{U,D}(\tau(r))$, where $\tau(r)=(r^2+a^2-b^2)/(2ar)$ and $F$ is
extended by $0,1$ outside $[-1,1]$. Polar integration and
Theorem~\ref{thm:main} give the inequality. Since $\tau(at_P)\le t_P$ and
$\tau(r)\to\infty$ as $r\to\infty$, some shell has threshold $t_P$.
For any nonregular tuple the comparison there is strict and, by continuity,
remains strict on an interval.

To move an interior center to the boundary, choose a hyperplane containing
the other $N-1$ centers. Slide the center normally away from the plane.
On each normal line the fixed balls cut concentric intervals, whose union
overlaps the moving interval in nonincreasing length. Iterate until all
centers reach the sphere.

If an optimizer required a slide, every slide would preserve volume and
the final tuple would be regular. In the last slide let $q$ be the projection of the moving
center and $h_0<h_1$ its initial and final distances to the plane.
The fixed centers are equidistant from $q$. At the midpoint of $q$ and a
fixed center $p_j$, that center is nearest among the fixed ones.
On the normal line there, the fixed union and moving interval have the
same half-length $L$, with
$4L^2=4b^2-|q-p_j|^2\ge h_1^2$ by the final edge length $2b_P$.
Their overlap therefore decreases by $h_1-h_0>0$.
Section lengths vary continuously, giving strict volume gain on a
neighborhood, a contradiction.
\end{proof}

\begin{corollary}[Radial-noise decoding]\label{cor:decoding}
Under the assumptions of Corollary~\ref{cor:balls}, let the signals $p_i$ be equiprobable and let independent additive noise
$Z$ have density $\psi(|z|)$ with $\psi$ nonincreasing. Then $p^*$ maximizes
the optimal probability of correct decoding. A nonregular tuple also
maximizes it precisely when $|p_i-p_j|\ge2\operatorname*{ess\,sup}|Z|$
for every $i\ne j$. In particular the maximizer for isotropic Gaussian
noise of any positive variance is unique up to orthogonal maps and relabeling.
\end{corollary}
\begin{proof}
Let $b_s$ be the radius of the superlevel ball $\{z:\psi(|z|)>s\}$, up to
its null boundary, taking $b_s=0$ for an empty level. Maximum likelihood
and layer cake give
\[
 P_c(p)=\frac1N\int_{\mathbb R^D}\max_i\psi(|y-p_i|)\,dy
       =\frac1N\int_0^\infty V_p(b_s)\,ds .
\]
For a nonregular tuple $d=\frac12\min_{i<j}|p_i-p_j|<b_P$ by
Corollary~\ref{cor:balls} at $b=b_P$. That corollary gives strict loss
exactly for $b_s>d$. By layer cake outside $B(0,d)$, such levels have
positive measure exactly when $\Pr\{|Z|>d\}>0$.
\end{proof}

For $N=D+1$ and equal norms, these conclusions give Farber's
Conjectures~$1,2,2'$ \cite[Section~1.9]{farber} and Conjectures~$1.3,2.1$
of Balitskiy, Karasev and Tsigler \cite{bkt}. Farber's Conjecture~3 also asks
for a comparison on each sphere of received signals. For $p_i=au_i$ and
uniform $\Theta$ on $S^{D-1}$, the decoding integrand at radius $r>0$ has
spherical average
\[
 \int_{S^{D-1}}\max_i\psi(|r\theta-au_i|)\,d\sigma(\theta)
 =\mathbb E\!\left[\psi\!\left(\sqrt{r^2+a^2-2ar\,h_U(\Theta)}\right)\right].
\]
The function $h\mapsto\psi(\sqrt{r^2+a^2-2arh})$ is nondecreasing on $[-1,1]$.
Theorem~\ref{thm:main} therefore maximizes this average at $\Delta_N$ for each $r$.

\subsection{Radial measures of circumscribed simplices}
Write $a\overline B$ for the closed ball of radius $a>0$ centered at zero,
and define the regular circumscribed simplex
$T_a=\bigcap_{i=1}^{D+1}\{x:\langle v_i,x\rangle\le a\}$,
where $(v_i)=\Delta_{D+1}$. The same angular comparison works with every
nonnegative radial weight.

\begin{corollary}[Tanner's spherical sections]\label{cor:shell}
Let $Q$ be the intersection of $D+1$ closed half-spaces containing
$a\overline B$, and let $s_Q(r)=\mathcal H^{D-1}(Q\cap rS^{D-1})$. Then
$s_Q(r)\ge s_{T_a}(r)$ for every $r>0$. For a simplex whose facets are
tangent to the centered inball, this is Tanner's Conjecture~2
\cite[p.~615]{tanner}.
\end{corollary}
\begin{proof}
Write $Q=\bigcap_i\{\langle u_i,x\rangle\le b_i\}$, where $|u_i|=1$ and
$b_i\ge a$. It contains $P_U=\{h_U\le a\}$. For $r>0$,
\[
 \frac{s_Q(r)}{|S^{D-1}|r^{D-1}}\ \ge\ F_{U,D}(a/r)
 \ \ge\ F_{\Delta_{D+1},D}(a/r)
 =\frac{s_{T_a}(r)}{|S^{D-1}|r^{D-1}}.
\]
Here $F=1$ above~$1$ and the middle inequality is Theorem~\ref{thm:main}.
For tangent facets the first inequality is an identity. Tanner's
Conjecture~1 instead matches the volumes cut out by a ball, allowing the
regular simplex to have a different inradius.
\end{proof}

\begin{corollary}[Radial and Gaussian simplex measures]\label{cor:radial}
For $Q$ as in Corollary~\ref{cor:shell} and every locally finite
rotation-invariant Borel measure $\mu$ on $\mathbb R^D$,
$\mu(Q)\ge\mu(T_a)$. If $\mu$ has an almost everywhere positive Lebesgue
density, equality holds precisely for orthogonal images of $T_a$.
In particular this proves Conjectures~3.3 and~3.4 of~\cite{bkt}.
\end{corollary}
\begin{proof}
Integrate the shell fractions in Corollary~\ref{cor:shell} against the
distribution of the radius under $\mu$, adding any common mass at zero.
If $U$ is nonregular, the angular inequality is strict at $r=a/t_P$ and
on a neighborhood by continuity. If $U$ is regular but some $b_i>a$,
all the inequalities of $Q$ are strict at $au_i$. Thus $Q\setminus P_U$
contains an open set just beyond this point. A positive density gives
strict inequality in either case, since the compact set $T_a$ has finite
measure. Truncating a nonnegative radial density and passing to the
limit also gives the non-strict comparison for extended integrals.
\end{proof}
The Gaussian case recovers~\cite[Corollary~1.2]{mul}.

\subsection{Circumscribed spherical simplices and their polars}
On the unit $d$-sphere $S^d\subset\mathbb R^{d+1}$, write $B_o(s)$ for
the closed geodesic ball of radius $s$ about $o$. A spherical simplex is
the geodesic convex hull of $d+1$ independent vertices in an open
hemisphere. For $0<a<\pi/2$ let $T$ be a regular spherical simplex
circumscribed about $B_o(a)$.

\begin{corollary}[The spherical inball problem]\label{cor:spherevol}
For $d\ge2$, every spherical $d$-simplex $S$ containing $B_o(a)$ satisfies
\[
 \operatorname{vol}_d\bigl(S\cap B_o(R)\bigr)
 \ \ge\ \operatorname{vol}_d\bigl(T\cap B_o(R)\bigr)
 \qquad(0<R\le\pi).
\]
For the total volume, equality holds precisely for images of $T$ under
isometries fixing $o$. This answers Basit and L\'angi's Problem~1 for
$d\ge4$~\cite{basit}.
\end{corollary}
\begin{proof}
Write the $i$th facet hemisphere as $\langle n_i,x\rangle\ge0$.
Since it contains $B_o(a)$, its inward unit normal is
$n_i=\sin(b_i)o-\cos(b_i)u_i$ with $a\le b_i\le\pi/2$ and $u_i$ a unit
vector in $o^\perp$. If $b_i=\pi/2$, choose $u_i$ arbitrarily. On the
geodesic sphere $x=o\cos s+\theta\sin s$, $0<s<\pi/2$, the facet condition
is $\langle u_i,\theta\rangle\le\tan(b_i)\cot s$ when $b_i<\pi/2$ and is
automatic otherwise. Consequently the angular fraction inside $S$ is at
least $F_{U,d}(\tan(a)\cot s)$. For $T$ the fraction is exactly
$F_{\Delta_{d+1},d}(\tan(a)\cot s)$. Theorem~\ref{thm:main} orders these
quantities, taking $F=1$ above~$1$. Moreover, $T$ lies entirely in the open
hemisphere about $o$. Indeed, summing its facet inequalities gives
$\langle o,x\rangle\ge0$, and equality would force $\theta$ orthogonal
to all the regular normals in $o^\perp$, which span that space.
Integrating the shell comparison with area element proportional to
$\sin^{d-1}(s)\,ds$ proves the inequality for every $R$.

If $U$ is nonregular, the inequality is strict on an interval about
$s=\arctan(\tan(a)/t_P)$, where $t_P$ is taken for $N=d+1$.
If $U$ is regular and $b_i>a$ for some $i$, the regular tangent point
$o\cos a+u_i\sin a$ satisfies every defining inequality of $S$ strictly.
A neighborhood therefore contributes positive volume beyond that facet of
$T$. This proves uniqueness.
\end{proof}

G.~Fejes T\'oth's Question~6 asks for the largest intersection with a
fixed ball when the simplex volume is prescribed~\cite{bdy}. Its comments
identify the fixed-inball conjecture as a consequence. This latter
conjecture is also Open Problem~2 of Bezdek and L\'angi
\cite[p.~9]{bezlangi}. The hyperbolic volume assertion in the latter
problem was already proved in every dimension by Basit and L\'angi
\cite[Theorem~2]{basit}, who also proved the spherical tetrahedron case.
Their hyperbolic result can also be recovered from the shell comparison.
In the Klein model centered at the inball, a compact hyperbolic simplex
is a Euclidean simplex in the open unit ball containing
$(\tanh a)\overline B$. Cut it at each Euclidean radius $r<1$ and integrate
the inequalities of Corollary~\ref{cor:shell} with volume density
$(1-|x|^2)^{-(d+1)/2}$. The regular Euclidean comparison simplex lies in
the model ball: if the given simplex lies in $r_0\overline B$, $r_0<1$,
the shell comparison at every $r>r_0$ puts the regular simplex in
$r_0\overline B$ as well.

The spherical total-volume conclusion also follows from the Gaussian
comparison of~\cite{mul}. For independent standard Gaussians
$Z\in\mathbb R$ and $G\in o^\perp$, the direction of $Zo+G$ is uniform
on $S^d$. On $Z>0$, the event
$\max_i\langle u_i,G\rangle\le Z\tan a$ ensures membership in $S$ and
is the exact event for regular tangent facets. Conditioning on $Z$ gives
the total-volume bound. The spherical cap theorem gives the comparison
before integration, at each distance from $o$.

\begin{corollary}[Spherical mean width]\label{cor:spherewidth}
Among spherical $d$-simplices contained in $B_o(b)$, $0<b<\pi/2$,
the regular simplex inscribed in the ball uniquely maximizes $U_1$, up
to isometries fixing $o$. Here $2U_1(K)$ is the probability that a
uniform random great hypersphere meets $K$.
\end{corollary}
\begin{proof}
Use the polar $K^*=\{y\in S^d:\langle y,x\rangle\ge0\ \text{for all }x\in K\}$.
A great hypersphere misses $K$ precisely when one of its unit normals
belongs to the interior of $K^*$. The two possible signs give
$U_1(K)=\tfrac12-\operatorname{vol}_d(K^*)/\operatorname{vol}_d(S^d)$,
as in~\cite[Remark~6]{basit}. Polarity reverses inclusion and
$B_o(b)^*=B_o(\pi/2-b)$. The polar of an inscribed regular simplex is
regular and circumscribed about this polar ball. Apply
Corollary~\ref{cor:spherevol} to $K^*$ and use $K^{**}=K$ for uniqueness.
\end{proof}

\subsection{Independent sets in transitive graphs}\label{sec:graphs}
For $-d\le\lambda<d$, let $q_d(\lambda)$ denote the positive-orthant
probability of $d$ centered Gaussian variables with unit variances and
common correlation $(d-2-\lambda)/(2(d-1))$.

\begin{corollary}[Harangi--Vir\'ag bound]\label{cor:graph}
If $G=(V,E)$ is a nonempty finite simple $d$-regular arc-transitive graph,
$d\ge3$, then, for every adjacency eigenvalue $\lambda<d$, the
invariant Gaussian eigenvector at $\lambda$ has strict local-maximum
probability at least $q_d(\lambda)$ at each vertex. In particular
$\alpha(G)\ge |V|q_d(\lambda_{\min})$.
\end{corollary}
\begin{proof}
Project a standard Gaussian in $\mathbb R^V$ onto the $\lambda$-eigenspace
and rescale to unit marginal variance, obtaining $X$. Arc-transitivity
and $\sum_{w\sim v}X_w=\lambda X_v$ give
$\mathbb E X_vX_w=c=\lambda/d$ along every edge.
For $c>-1$, the standardized residuals
$(X_w-cX_v)/\sqrt{1-c^2}$ are independent of $X_v$ as a vector.
By Corollary~\ref{cor:gaussian}, replacing these residuals by an independent
regular-simplex Gaussian vector $Z$ increases their maximum in stochastic
order, hence lowers the probability that $v$ is a strict local maximum.
The comparison event is positivity of
$\sqrt{(1-c)/2}\,X_v-\sqrt{(1+c)/2}\,Z_w$ for every $w\sim v$.
These variables have the correlation defining $q_d(\lambda)$.
If $c=-1$, all neighbors equal $-X_v$ and the probability is $1/2=q_d(-d)$.
Strict local maxima form an independent set, so taking expectations proves the bound.
\end{proof}
Harangi and Vir\'ag~\cite[Section~2.2]{hv} explained this implication of
the cap conjecture. Mulgund~\cite[Corollary~6.3 and Proposition~C.2]{mul}
proved the independence and local-maximum bounds by Gaussian comparison.

\begin{corollary}[Independent sets on infinite arc-transitive graphs]\label{cor:infinite}
Let $G$ be an infinite connected $d$-regular arc-transitive graph,
$d\ge3$, and let $\lambda_*$ be the bottom of its adjacency spectrum.
For every $\eta>0$ there exists a random independent set $I$ obtained
equivariantly from independent identically distributed vertex labels with
$\Pr(v\in I)\ge q_d(\lambda_*)-\eta$ at every vertex.
\end{corollary}
\begin{proof}
Harangi and Vir\'ag~\cite[Theorem~4 and Section~3.3]{hv} construct an
invariant unit-variance Gaussian field satisfying the eigenvector equation
at $\lambda_*$ as a distributional limit of equivariant functions of
independent vertex labels. At a vertex and its neighbors the preceding
covariance argument gives strict local-maximum probability at least
$q_d(\lambda_*)$. Strict local maximality is open in these $d+1$ coordinates,
so the limit inferior of the approximating probabilities is at least this
value. Take the strict local maxima of one such approximation.
\end{proof}

Harangi and Vir\'ag also asked whether vertex-transitivity alone suffices,
at least for eigenvalues sufficiently close to $-d$
\cite[Conjecture~2.10]{hv}. The following family rules out every nontrivial
uniform cutoff at one fixed degree.

\begin{proposition}[Vertex transitivity]\label{prop:vertex}
There are connected vertex-transitive graphs of degree $33$ with least
eigenvalue arbitrarily close to $-33$ and independence ratio strictly
smaller than $q_{33}(\lambda_{\min})$.
\end{proposition}
\begin{proof}
Take the Cartesian product $G_m=K_{31,31}\mathbin{\square}C_{2m+1}$
for $m\ge1$, and put $\delta=\pi/(2m+1)$. Automorphisms of the factors
act transitively on vertices. The adjacency eigenvalues are sums of those
of the two factors, giving
$\lambda_{\min}=-31-2\cos\delta=-33+\varepsilon$ with
$\varepsilon=2(1-\cos\delta)\le\delta^2$. Each cycle fiber contains at
most $m$ vertices of an independent set, hence
$\alpha(G_m)/|V(G_m)|\le m/(2m+1)=\tfrac12-\delta/(2\pi)$.

For these parameters the correlation defining $q_{33}$ is
$\rho=1-\varepsilon/64$. Write the equicorrelated variables as
$\sqrt{\rho}\,Z_0-\sqrt{1-\rho}\,Z_i$ for independent standard normals.
With $M=\max_{1\le i\le33}Z_i$ and $\Phi$ the standard normal distribution
function, this gives $q_{33}=\mathbb E\Phi(-M\sqrt{\varepsilon/(64-\varepsilon)})$.
Since $\sup\Phi'=1/\sqrt{2\pi}$ and
$\mathbb E\max_i|Z_i|\le\sqrt{2\log 66}$, we have
\[
 q_{33}\ \ge\ \tfrac12-\delta\sqrt{\frac{\log 66}{\pi(64-\delta^2)}}
 \ >\ \tfrac12-\frac{\delta}{2\pi}.
\]
The expectation estimate follows by applying the exponential moment
bound to the $66$ variables $\pm Z_i$, and the strict inequality uses
$4\pi\log 66<64-\pi^2/9$ and $\delta\le\pi/3$.
Strict local maxima of any invariant random vertex field form an
independent set, so their vertex probability cannot reach the proposed bound.
\end{proof}

\section*{Acknowledgments}
OpenAI's ChatGPT assisted in developing the reflection-based presentation
of the proof, checking intermediate arguments, locating references and
drafting the manuscript.


\begin{thebibliography}{99}
\bibitem{bkt}
A. Balitskiy, R. Karasev and A. Tsigler,
Optimality of codes with respect to error probability in Gaussian noise,
\href{https://arxiv.org/abs/1701.07986}{arXiv:1701.07986} (2017).
\bibitem{basit}
B. Basit and Z. L\'angi, Discrete isoperimetric problems in spaces of
constant curvature, \emph{Mathematika} \textbf{69} (2023), 33--50.
\href{https://doi.org/10.1112/mtk.12175}{doi:10.1112/mtk.12175}.
\bibitem{bdy}
K. Bezdek, A. Deza and Y. Ye, Selected open problems in discrete geometry
and optimization, in \emph{Discrete Geometry and Optimization},
Fields Institute Communications \textbf{69}, Springer, 2013, 321--336.
\bibitem{bezlangi}
K. Bezdek and Z. L\'angi, \emph{Volumetric Discrete Geometry},
Chapman and Hall/CRC, 2019.

\bibitem{bo}
C. Borell, Convex set functions in $d$-space,
\emph{Period. Math. Hungar.} \textbf{6} (1975), 111--136.
\bibitem{bl}
H. J. Brascamp and E. H. Lieb,
On extensions of the Brunn--Minkowski and Pr\'ekopa--Leindler theorems,
including inequalities for log concave functions, and with an application
to the diffusion equation,
\emph{J. Funct. Anal.} \textbf{22} (1976), 366--389.
\bibitem{farber}
S. M. Farber, \emph{On the Signal Selection Problem for Phase Coherent
and Incoherent Communication Channels}, Ph.D. thesis, California
Institute of Technology, 1968. \href{https://doi.org/10.7907/2JDG-ST74}{doi:10.7907/2JDG-ST74}.
\bibitem{ft48}
L. Fejes T\'oth, The isepiphan problem for $n$-hedra,
\emph{Amer. J. Math.} \textbf{70} (1948), 174--180.
\bibitem{ft}
L. Fejes T\'oth, Extremum properties of the regular polyhedra,
\emph{Canad. J. Math.} \textbf{2} (1950), 22--31.
\bibitem{gardner}
R. J. Gardner, The Brunn--Minkowski inequality,
\emph{Bull. Amer. Math. Soc. (N.S.)} \textbf{39} (2002), 355--405.
\bibitem{hv}
V. Harangi and B. Vir\'ag, Independence ratio and random eigenvectors in
transitive graphs, \emph{Ann. Probab.} \textbf{43} (2015), 2810--2840. \href{https://arxiv.org/abs/1308.5173}{arXiv:1308.5173} (2013).
\bibitem{klz}
Z. Kabluchko, A. E. Litvak and D. Zaporozhets, Mean width of regular polytopes
and expected maxima of correlated Gaussian variables, \emph{J. Math. Sci.
(N.Y.)} \textbf{225} (2017), 770--787. \href{https://arxiv.org/abs/1511.08479}{arXiv:1511.08479}.
\bibitem{litvak}
A. E. Litvak, Around the simplex mean width conjecture, in
\emph{Analytic Aspects of Convexity}, Springer, 2018, 73--84.

\bibitem{ls}
H. J. Landau and D. Slepian, On the optimality of the regular simplex code,
\emph{Bell Syst. Tech. J.} \textbf{45} (1966), 1247--1272.
\bibitem{mulweak}
A. Mulgund, Stochastic domination of Gaussian maxima: A resolution of
the weak simplex conjecture, \href{https://arxiv.org/abs/2607.14087}{arXiv:2607.14087} (2026).
\bibitem{mul}
A. Mulgund, Stochastic domination of Gaussian maxima by the regular simplex,
\href{https://arxiv.org/abs/2609.28452}{arXiv:2609.28452} (2026).
\bibitem{rice}
S. O. Rice, Communication in the presence of noise---probability of error
for two encoding schemes, \emph{Bell Syst. Tech. J.} \textbf{29} (1950),
60--93.
\bibitem{su}
M. Su, K. Yang, H. Xu and C.-L. I, The equality cases of the weak simplex
conjecture, \href{https://arxiv.org/abs/2608.19093}{arXiv:2608.19093} (2026).
\bibitem{tanner}
R. M. Tanner, Some content maximizing properties of the regular simplex,
\emph{Pacific J. Math.} \textbf{52} (1974), 611--616.

\bibitem{jlt}
J. Jin, J. Li and H. Tan,
\emph{The regular simplex maximizes the union of congruent spherical caps},
preprint, Zenodo, 2026.
\href{https://doi.org/10.5281/zenodo.24578404}{doi:10.5281/zenodo.24578404}.

\bibitem{jkw}
J. Jin, Z. T. Ke and J. Wang, Applications of Royen's Gaussian correlation
inequality in high-dimensional testing,
\href{https://arxiv.org/abs/2610.15188}{arXiv:2610.15188} (2026).
\end{thebibliography}
\end{document}